\documentclass[11pt,a4paper,reqno]{amsart}
\usepackage[T1]{fontenc}
\usepackage{lmodern}
\usepackage{amsmath,amssymb,mathtools,booktabs,microtype}
\usepackage[a4paper,textwidth=158mm,textheight=241mm,centering,headsep=6mm,headheight=14pt]{geometry}
\usepackage[unicode,hidelinks]{hyperref}
\hypersetup{
  pdftitle={Suprema of unconditional log-concave processes and the entropy of exponential tilts},
  pdfauthor={Witold Bednorz},
  pdfsubject={Probability theory. Majorizing measures for canonical processes},
  pdfkeywords={log-concave vectors, majorizing measures, exponential tilts, relative entropy, Bernoulli processes},
  bookmarksnumbered=true,bookmarksopen=false}
\newtheorem{thm}{Theorem}[section]
\newtheorem{lem}[thm]{Lemma}
\newtheorem{prop}[thm]{Proposition}
\newtheorem{cor}[thm]{Corollary}
\theoremstyle{remark}
\newtheorem{rem}[thm]{Remark}
\numberwithin{equation}{section}
\newcommand{\E}{\mathbb E}
\newcommand{\Prob}{\mathbb P}
\newcommand{\KL}{\mathrm{KL}}
\newcommand{\R}{\mathbb R}
\newcommand{\Q}{\mathcal Q}
\newcommand{\F}{\mathcal F}
\newcommand{\G}{\mathcal G}
\newcommand{\U}{\mathcal U}
\newcommand{\supp}{\operatorname{supp}}
\newcommand{\co}{\operatorname{conv}}
\newcommand{\ind}{\mathbf 1}
\newcommand{\ip}[2]{\langle #1,#2\rangle}
\newcommand{\dd}{\,\mathrm d}
\newcommand{\cost}{\mathcal R_D}
\newcommand{\ve}{\varepsilon}
\newcommand{\pp}{\mathcal P}
\newcommand{\mc}{\mathcal C}
\newcommand{\lead}[1]{\par\smallskip\noindent\textit{#1}\enspace}
\newcommand{\arxivref}[1]{\mbox{\href{https://arxiv.org/abs/#1}{arXiv:#1}}}

\title[Suprema of log-concave processes and tilt entropy]
{Suprema of unconditional log-concave processes\\
and the entropy of exponential tilts}
\author{Witold Bednorz}
\address{Institute of Mathematics, University of Warsaw, Banacha 2,
02-097 Warszawa, Poland}
\email{W.Bednorz@mimuw.edu.pl}
\date{December 2026}

\begin{document}
\begin{abstract}
Let $X$ be an unconditional log-concave random vector in $\R^d$ and let
$t_1,\ldots,t_m\in\R^d$. We characterize the expected supremum of the process
$(\ip{t_i}X)_{i\le m}$ using a single probability measure on the index set and
only the one-dimensional laws of the increments. If $D_X(h)$ is the relative
entropy of the exponential tilt of the law of $X$ by $h$ with respect to the
original law, then
\[
 \E\max_{i\le m}\ip{t_i}X\asymp
 \min_{\pi}\max_{i\le m}\int_0^\infty
 -\log\left(\sum_{j=1}^m\pi_j e^{-D_X((t_i-t_j)/s)}\right)\dd s .
\]
The minimum runs over probability vectors on the labels. The constants are
universal, the coordinates may be dependent and no moment growth condition
is required. More generally, let $B$ be the largest value of $\E\ip{t_I}X$
over couplings of $X$ with a label $I$ of prescribed law. We define an integral
$\mathcal R$ by minimizing the sum of mutual information and tilt entropy
over self-couplings of this law at each scale. We prove
$(4/27)B\le\mathcal R\le CB$. The lower bound holds for every centered
log-concave vector by the Pr\'ekopa--Leindler inequality. The upper bound
uses the Bernoulli process theorem and a count of the coordinate sets that
occur frequently among the largest entries of the rows.
\end{abstract}
\maketitle

\section{Introduction}

\subsection{The problem}
Let $T=(t_i)_{i=1}^m$ be a nonempty finite list in $\R^d$, with repetitions
allowed, and let $X$ be an integrable random vector with law $\mu$. We ask
how to determine
\[
 W_X(T)=\E\max_{i\le m}\ip{t_i}X
\]
from the laws of the increments $\ip{t_i-t_j}X$. For Gaussian processes the
majorizing measure theorem of Fernique and Talagrand
\cite{Fer,T87,T14} gives a characterization in terms of the canonical
distance. For Bernoulli processes the theorem of Bednorz and Lata{\l}a
\cite{BL} gives a decomposition into a Gaussian part and an $\ell_1$ part.

Here $X$ is log-concave and unconditional. Thus its law has a log-concave
density on its linear span and is invariant under every coordinate sign
change. The signs can be chosen independently, but the magnitudes need
not be independent. We obtain a formula in which a single probability
measure on the labels works at every scale. The cost of comparing two
labels is the entropy of an exponential tilt in their difference direction.

We prove the stronger statement in which the law of the selected label is fixed.
For a probability vector $\rho$ on $[m]=\{1,\ldots,m\}$ put
\[
 B_X(T,\rho)=\sup\big\{\E\ip{t_I}X:\ I\sim\rho,\ X\sim\mu\big\},
\]
where the supremum is over all couplings. A maximizing label, with ties
broken measurably, shows that $W_X(T)=\max_\rho B_X(T,\rho)$.
For fixed $\rho$ the selection must meet the prescribed masses and may be
far from a pointwise maximizer.

\newpage
\subsection{Main results}
Write $\Lambda(h)=\Lambda_X(h)=\log\E e^{\ip hX}$. For $\Lambda(h)<\infty$ put
\[
 \frac{\mathrm d\mu_h}{\mathrm d\mu}(x)=e^{\ip hx-\Lambda(h)},\qquad
 D(h)=D_X(h)=\KL(\mu_h\Vert\mu)=\ip h{\nabla\Lambda(h)}-\Lambda(h).
\]
Otherwise put $D(h)=+\infty$. The finite domain is open by log-concavity (Section~\ref{basic}).
In particular, for $Z=\ip vX$ and $\lambda_Z(t)=\log\E e^{tZ}$,
\[
 D(v/s)=s^{-1}\lambda_Z'(1/s)-\lambda_Z(1/s)
\]
whenever the transform is finite. Thus the cost of each increment can be
computed from its own distribution.

Let $\Pi(\rho,\rho)$ denote the set of joint laws of two labels with both
marginals equal to $\rho$. For $s>0$ define
\begin{equation}\label{areaDef}
 \begin{split}
 R(s)=R_{T,\rho}(s)
 &=\min_{Q\in\Pi(\rho,\rho)}
 \left\{\KL(Q\Vert\rho\otimes\rho)+\sum_{i,j}Q_{ij}D((t_i-t_j)/s)\right\},\\
 \cost(T,\rho)&=\int_0^\infty R(s)\dd s .
 \end{split}
\end{equation}
We use $0\cdot\infty=0$ and $0\log 0=0$. The first term is the mutual
information of the two labels. The minimum exists by compactness and lower
semicontinuity, and the diagonal coupling gives a finite value.
The minimizing coupling may depend on $s$.

\begin{thm}\label{main}
There is a numerical constant $C$ such that for every unconditional log-concave
vector $X$, every finite list $T$ and every probability vector $\rho$ on its labels,
\begin{equation}\label{mainbound}
 \frac4{27} B_X(T,\rho)\ \le\ \cost(T,\rho)\ \le\ C B_X(T,\rho).
\end{equation}
The lower bound holds for every centered log-concave vector $X$.
\end{thm}

For a probability vector $\pi$ on $[m]$ put
\begin{equation}\label{defF}
 F_\pi(i)=\int_0^\infty
 -\log\left(\sum_j\pi_j e^{-D((t_i-t_j)/s)}\right)\dd s
 \ \in[0,\infty].
\end{equation}
Here $e^{-\infty}=0$ and $-\log0=+\infty$.

\begin{cor}\label{onecor}
For $X$ unconditional and log-concave, with the same $C$,
\begin{align}
 \tfrac4{27} B_X(T,\rho)
 &\le\inf_\pi\sum_i\rho_i F_\pi(i)
 \le\sum_i\rho_i F_\rho(i)\le\cost(T,\rho)\le C B_X(T,\rho),\label{oneprior}\\
 \tfrac4{27}W_X(T)&\le\min_\pi\max_{i\le m} F_\pi(i)\le C W_X(T).\label{onewidth}
\end{align}
The leftmost inequalities in both displays hold for every centered log-concave $X$.
\end{cor}

In particular $W_X(T)\asymp\sup_\rho\cost(T,\rho)$. In \eqref{onewidth}
we choose $\pi$ before integrating and before taking the maximum over labels.
For standard Gaussian $X$ we have $D(h)=\|h\|_2^2/2$, so the kernel in
\eqref{defF} is $\exp(-\|t_i-t_j\|_2^2/(2s^2))$.
For general $X$, Remark~\ref{nodiff} gives an equivalent kernel that requires
only two evaluations of the Laplace transform.

\begin{rem}\label{scope}
The comparisons are unchanged by a common translation of the rows.
They also hold for any linear image $X=AZ$ of an unconditional log-concave
vector $Z$, since $D_X(h)=D_Z(A^\top h)$ and
$\ip{t_i}X=\ip{A^\top t_i}Z$. The upper bound in \eqref{mainbound} concerns
the integral. We do not obtain a pointwise upper bound for $R(s)$ in terms of
the information in Section~\ref{reverse}, or an extension of the upper bound
to arbitrary centrally symmetric log-concave vectors.
\end{rem}

\subsection{Related results}
For independent symmetric coordinates with log-concave tails, early results
under growth assumptions include those of Talagrand~\cite{T94} and
Lata{\l}a~\cite{L97}. For the related Sudakov minoration problem for
log-concave vectors see~\cite{L14}. Liu~\cite{Liu25,Liu}
related Gaussian suprema and optimal couplings to integrals of
rate-distortion functions. See also the Bayesian proofs of the Gaussian
and Bernoulli theorems by Zadik~\cite{Zadik} and Liu and Zadik~\cite{LZ},
respectively.

Hu, Wang and Wu~\cite{HWW} obtained a prescribed-law comparison and a
single-measure characterization for independent symmetric variables with
log-concave tails without a doubling condition. See also their decomposition
theorem~\cite{HWW2} and the variational proof of Bednorz, Martynek and
Meller~\cite{BMM}. In those comparisons the costs are built from the
individual tail potentials. Our hypothesis concerns the joint law.
It allows dependence between the magnitudes, whereas the independent
log-concave-tail setting also includes discrete examples such as random
signs. In the product case $\Lambda_X$ and
$D_X$ are sums of their one-dimensional counterparts. For dependent
coordinates a sum of marginal costs would in general lose information.

In the companion manuscript~\cite{B} the width is reduced to a regular
part and a positive process. For a list $V=(v_i)$ the latter is
\[
 P_X(V)=\E\max_i\ip{|v_i|}{|X|}.
\]
It retains the joint distribution of the magnitudes. We include the
decomposition and its proof in Section~\ref{decomp}. Our main task is to
control the integral in \eqref{areaDef} for the positive part.

\subsection{Why the joint law matters}
Even within the unconditional log-concave class, the coordinate marginals
alone cannot determine the answer up to a numerical factor. Let $U$ be
uniform on the unit ball of $\ell_1^d$, and let $V$ have independent
coordinates with the same individual laws. Both vectors are unconditional
and log-concave. By slicing the ball,
$\Prob\{U_1\ge1/2\}=2^{-d-1}$. Hence
\[
 p:=\Prob\{V_c\ge1/2\text{ for all }c\}=2^{-d(d+1)}.
\]
Take the two rows $0$ and $\mathbf 1=(1,\ldots,1)$, giving the second row
mass $p$. For $U$ the prescribed gain is at most $p$, since
$\ip{\mathbf 1}U\le1$. For $V$ we may select the second row precisely on the
displayed event, giving a gain of at least $pd/2$.

A gap of order $d$ also occurs for widths. Take $1/p$ independent copies of each
vector and use as rows the indicators of the blocks together with zero. For the copies
of $U$ the width is at most one. For the copies of $V$ it is at least
$(1-e^{-1})d/2$, since the displayed event occurs in some block with
probability at least $1-e^{-1}$. The increment laws in \eqref{defF}
retain this dependence.

\subsection{Outline}
For the lower bound we express $B_X(T,\rho)$ as the integral of the mutual
information $I(u)$ of an optimal coupling at temperature $u$. In
Section~\ref{reverse} we interpolate two posterior probabilities to obtain
$(1-\sqrt{s/u})I(u)\le R(s)$ for $0<s<u$. The proof allows an arbitrary
second marginal, which will be important for Corollary~\ref{onecor}.

For the upper bound we first seek $\cost(T,\rho)\le C W_X(T)$ uniformly
in $\rho$. Section~\ref{area} reduces this to bounding a sum of increments of
support functions of Cram\'er sublevel sets. Each summand is evaluated
on a pair of rows whose labels have the prescribed law and must lie in a
common cell of a given partition. Section~\ref{decomp} reduces the estimate
to Proposition~\ref{positive} for the positive process.

At a dyadic order $q$ we consider the $q$ largest entries of each row in
absolute value. We call their positions the \emph{head}. In
Section~\ref{frequent} we remove sets that occur in many heads and encode
the removed coefficients. This gives an upper radius $U_q$. In
Section~\ref{pairs} we sample two labels from a common observation. Their
heads can overlap, which gives a lower radius $L_q$ with a fractional
loss. To compare the radii we must control the total loss over all orders.
Lemma~\ref{acq} does this by finding a single observation of the magnitudes
that meets a sequence of requirements along a row. The key is that only
previously unused coordinates contribute to each new requirement.
Section~\ref{join} then compares $U_q$ with $L_{\kappa q}$ with coefficient
one, allowing the sum to telescope. Finally, Section~\ref{prior} transfers
the width bound on sublists to the prescribed gain, and Section~\ref{one}
proves the single-measure formula.

\subsection{Notation}
All logarithms are natural unless a base is indicated. The letters $C,C',c$
denote positive numerical constants that may change from line to line.
The notation $\asymp$ means two inequalities with numerical constants.
We write $|v|$ for the vector of absolute values, $v\odot w$ and $v\wedge w$
for coordinatewise product and minimum, and $v_A=v\odot\ind_A$ for
restriction to a set $A$ of coordinates with zeroes elsewhere.
Throughout, $\Q=\{1,2,4,\ldots\}$ and $\kappa=256=2^8$. Sums over orders
$p,q$ run over $\Q$ unless otherwise specified. We write $H$ for entropy,
$I(\cdot\,;\cdot)$ for mutual information and $\KL$ for relative entropy.

\section{Preliminaries}\label{basic}
\subsection{Exponential tilts and Cram\'er sublevel sets}
In this subsection $X$ is an arbitrary centered log-concave vector.
We may project the rows onto the linear span of $X$ and work there. Every one-dimensional projection of a
log-concave vector has exponential moments near the origin. Applying
H\"older's inequality to the coordinates gives the same assertion for the
vector. Every finite tilt is again log-concave, so the domain of $\Lambda$
is open. Write
\[
 G_s(v)=s\Lambda(v/s),\qquad \Lambda^*(z)=\sup_h(\ip hz-\Lambda(h)),
 \qquad K_p=\{z:\Lambda^*(z)\le p\}.
\]
The sets $K_p$ are compact, since $\Lambda$ is bounded near zero.
They are convex and contain zero. Put
$A_p(v)=\sup_{z\in K_p}\ip vz$ and $\Delta_p=A_p-A_{p/2}$.

\begin{lem}\label{tilts}
For $v\in\R^d$ and $p,s>0$,
\begin{align}
 G_s(v)&=\int_s^\infty D(v/a)\dd a,\label{persp}\\
 A_p(v)&=\inf_{a>0}\{pa+G_a(v)\}
       =\int_0^\infty\min(p,D(v/a))\dd a,\label{Ap}\\
 D(v/s)>p&\ \Longrightarrow\ \Delta_p(v)\ge ps/2,\label{cross}\\
 \Prob\{\ip vX>A_p(v)\}&\le e^{-p}.\label{markov}
\end{align}
The function $A_p$ is sublinear and $A_{up}\le uA_p$ for $u\ge1$.
If $X$ is symmetric, $A_p$ is a seminorm and
\begin{equation}\label{pert}
 \Delta_p(v+e)\le\Delta_p(v)+2A_p(e).
\end{equation}
If $X$ is unconditional, $A_p$ is nondecreasing in the absolute
coordinate values. In particular $A_p(v_S)\le A_p(v)$ for any $S$.
\end{lem}
\begin{proof}
If $\ip vX=0$ almost surely the first four assertions are immediate.
Otherwise, on the finite part of the ray $tv$, $t>0$, we have
\[
 \frac{\mathrm d}{\mathrm dt}D(tv)=t\operatorname{Var}_{\mu_{tv}}(\ip vX),
 \qquad
 \frac{\mathrm d}{\mathrm ds}G_s(v)=-D(v/s)
 \quad\text{when }t=1/s .
\]
Thus $D(tv)$ increases with $t$. In particular $R(s)$ is nonincreasing
in $s$. Since $\Lambda(h)=O(\|h\|_2^2)$ at zero, $G_s(v)\to0$ as
$s\to\infty$. Integration proves \eqref{persp} wherever $G_s(v)<\infty$.
At a finite endpoint of the domain on the ray, $\Lambda$ tends to infinity by Fatou's
lemma. Hence \eqref{persp} holds there by monotone convergence and
beyond it with both sides infinite. The tangent inequality
$D(h)\ge\Lambda(h)-2\Lambda(h/2)$ gives divergence of $D$ at that endpoint.
On an infinite ray with $v\ne0$, the tilt puts asymptotically full mass above every
fixed threshold below the essential supremum of $\ip vX$. Indeed compare with
any strictly higher threshold still having positive mass. These upper events can
have arbitrarily small original mass since the projection has a density.
For any such event $A$, relative entropy is at least
$\mu_{tv}(A)\log(1/\mu(A))-\log2$ by passing to the two atoms $A,A^c$.
Hence $D(tv)\to\infty$ also on this ray.

For a nonconstant projection take $s_p$ with $D(v/s_p)=p$. Fenchel's inequality gives
$\ip vz\le ps+s\Lambda(v/s)$ for every $z\in K_p$, and equality holds at
$s_p$ for $z=\nabla\Lambda(v/s_p)$, since $\Lambda^*(z)=D(v/s_p)=p$.
By \eqref{persp}, $ps_p+G_{s_p}(v)$ is precisely the integral in
\eqref{Ap}. On $(0,s)$ the two capped integrands differ by $p/2$ under
the assumption of \eqref{cross}. Exponential Markov at $1/s_p$ proves
\eqref{markov}.

As a support function, $A_p$ is sublinear. Convexity at zero gives
$K_{up}\subseteq uK_p$ for $u\ge1$. Symmetry gives $A_p(-e)=A_p(e)$,
so \eqref{pert} follows from the triangle inequalities at $p$ and $p/2$.
Under unconditionality, $K_p$ is invariant under coordinate sign changes.
Thus $A_p(v)=\max_{z\in K_p,\,z\ge0}\ip{|v|}z$, which gives the last assertion.
\end{proof}

\subsection{Normalization and estimates for the tails of rows}
In the rest of this section suppose that $X$ is unconditional and log-concave.
Delete coordinates which vanish almost surely. The linear span is then the
whole coordinate space by sign symmetry. The case $X=0$ is trivial.
Rescaling coordinates and rows inversely, we normalize $\E|X_c|=1$ for every $c$.
Let $Y=|X|$ and $\nu=\mathcal L(Y)$. We can realize $X=\ve\odot Y$
with $\ve$ uniform on $\{-1,1\}^d$ and independent of $Y$. On the positive
orthant the density of $Y$ is proportional to $e^{-V_0(y)}$, with
$V_0$ convex and coordinatewise nondecreasing, possibly infinite. Indeed
the signed potential is convex and even in each coordinate. The same
description holds for every coordinate marginal by Pr\'ekopa's theorem~\cite{P73}.

For each row $v_i$ let $S_q(i)$ be the set of positions of its $\min(q,d)$
largest entries in absolute value. Use the same order to break ties at all
orders. These heads are nested along a row.

\begin{lem}\label{tails}
For $p\ge1$,
\begin{align}
 \Lambda(h)&\le32\|h\|_2^2\qquad(\|h\|_\infty\le1/8),\notag\\
 A_p(v)&\le8p\|v\|_\infty+33\sqrt p\,\|v\|_2,\label{small}\\
 \sum_{q\in\Q} A_{\kappa q}((v_i)_{S_q(i)^c})&\le8320\|v_i\|_1.\label{tail}
\end{align}
\end{lem}
\begin{proof}
The survival function $\Prob(Y\ge tw)$ for $w\ge0$ is log-concave on $t\ge0$
by Pr\'ekopa's theorem. Its right derivative at zero is $-\sum_c w_cf_{Y_c}(0+)$,
by the first two inclusion-exclusion bounds, since bounded two-dimensional
marginal densities give pair intersections of order $O(t^2)$. The decreasing marginal densities have value at least $1/4$ at zero by
Markov at two. Thus $\Prob(Y\ge w)\le e^{-\|w\|_1/4}$. Expand
$\E\prod_c\cosh(h_cY_c)$ by writing each factor as one plus the integral of its
nonnegative derivative in $Y_c$. Domination by independent exponentials of mean four
gives $\Lambda(h)\le-\sum_c\log(1-16h_c^2)$ when $\|h\|_\infty\le1/8$.
Since $-\log(1-x)\le 2x$ for $0\le x\le1/4$, this proves the first bound.
For $v\ne0$, evaluating \eqref{Ap} at $s=8\|v\|_\infty+\|v\|_2/\sqrt p$
gives \eqref{small}. In particular $A_{\kappa q}(v)\le2576q\|v\|_1$ for $q\ge1$.
For decreasing absolute entries $a_j$ extended by zeros, the Euclidean tail beyond
$q$ is at most $\sum_{r\in\Q:r\ge q}\sqrt r\,a_{r+1}$ by splitting into $(r,2r]$.
Multiply by $\sqrt q$ and interchange the sums. Use $\sum_{q\le r}\sqrt q\le4\sqrt r$
on the dyadic grid and $\sum_{r\in\Q}r a_{r+1}\le2\sum_j a_j$ by preceding blocks.
This proves \eqref{tail} with constant $2(2048+4\cdot528)=8320$.
\end{proof}

\subsection{Coefficient precision}\label{codepage}
\begin{lem}\label{codelem}
Let $M>0$, $\|v_i\|_1\le M$, $p,q\in\Q$ with $p\le q$, and let $J$
be a known set of at most $p$ coordinates. Write $a=\|(v_i)_J\|_1$.
There is a record with at most $\exp(6p(1+\log(q/p)))$ possible values
which determines a vector obtained by rounding $(v_i)_J$ toward zero.
The rounding error $e$ satisfies
\begin{equation}\label{code}
 A_{\kappa q}(e)\le6000(p/q)^2(a+M/p^2).
\end{equation}
\end{lem}
\begin{proof}
Round $a$ up to the smallest $a'$ in
$\{2^jM/p^2:0\le j\le 2\log_2 p\}$ that is at least $a$. This includes the case
$a=0$, and $a'\le2(a+M/p^2)$. At order $q\in\Q$, $q\ge p$, round the coefficients
toward zero on mesh $\delta=(a'/p)(p/q)^3$.

The record consists of the grid index of $a'$ and the signed integers in the
known increasing order on $J$. Their absolute sum is at most $N=p(q/p)^3$.
Padding with zeros, the number of possibilities is bounded by
\[
 (1+2\log_2 p)\,2^p\binom{p+N}{p}.
\]
Indeed the unsigned counts are compositions with a slack variable. Using
$\binom{p+N}p\le[e(1+N/p)]^p$ bounds the logarithm of the count by $6p(1+\log(q/p))$.
Both the mesh and rounded vector are determined by the record.

The error satisfies $\|e\|_\infty\le\delta$ and $\|e\|_2\le\sqrt p\,\delta$.
By \eqref{small},
\[
 A_{\kappa q}(e)\le (2048q+528\sqrt{pq})\delta
 \le 6000(p/q)^2(a+M/p^2).\qedhere
\]
\end{proof}

Suppose that the sets $J_p(i)$ recorded for the first time at distinct $p$ are
disjoint along row $i$, and are already specified. At order $q$ we need only the
current precision for each $p\le q$. The log count is at most
\[
 6\sum_{p\le q}p(1+\log(q/p))\le 6(2+2\log 2)q\le21q .
\]
Let $a_{ip}=\|(v_i)_{J_p(i)}\|_1$ and denote by $e_{ipq}$ the error on
$J_p(i)$ at order $q$. Summing \eqref{code} over the precisions gives
\[
 \sum_q\sum_{p\le q} A_{\kappa q}(e_{ipq})
 \le 6000\cdot\tfrac43\sum_p(a_{ip}+M/p^2)<19000M .
\]
We have used $\sum_p a_{ip}\le M$ and $\sum_p p^{-2}=4/3$. Thus a small set can
stay in the record through arbitrarily many orders at a bounded total error.

\subsection{Four facts about log-concave densities}
\begin{lem}\label{density}
For any even full-dimensional log-concave density $g$ on $\R^l$,
\[
 g(x)\ge g(0)\exp(-2\Lambda_g^*(x)-2l\log 2)
\]
whenever $\Lambda_g^*(x)<\infty$.
\end{lem}
\begin{proof}
Finite cost puts $x$ in the interior of the support. Otherwise there is
$u\ne0$ with $\ip u{w-x}<0$ for almost every $w$ under $g$. Letting
$t\to\infty$ gives $\int e^{t\ip u{w-x}}g(w)\dd w\to0$, a contradiction.
For $V_g=-\log(g/g(0))$ we have $\E_g e^{V_g/2}\le2^l$ by integrating
$e^{-V_g(w)/2}\le e^{-V_g(w/2)}$. A subgradient $u$ of $V_g/2$ at $x$
then gives
$\Lambda_g(u)-\ip ux\le l\log 2-V_g(x)/2$.
This proves the assertion.
\end{proof}
\begin{lem}[Reflection]\label{reflect}
For $z\in K_q$, $z\ge0$ supported on at most $q$ coordinates, there is a probability
$\nu_z\le e^{7q}\nu$ such that
\[
 \int (y\wedge 2z)\,\nu_z(\dd y)\ge z
\]
coordinatewise.
\end{lem}
\begin{proof}
Work on the signed marginal of dimension $l=|\supp z|$, with density $f$.
The case $l=0$ is immediate. Its Cram\'er cost at the projected $z$ is at most $q$.
Indeed every test vector on the marginal extends by zero to the full space.
Apply Lemma~\ref{density} to the density $g$ of the average of two independent
copies with density $f$.
Its log transform is $2\Lambda_f(h/2)$ and so its cost at $z$ equals
$2\Lambda_f^*(z)\le2q$. Also $g(0)=2^l\int f^2\ge f(0)$ since
$f(x)^2\ge f(0)f(2x)$. Therefore
\[
 \int\min(f(x),f(2z-x))\dd x\ge\frac{g(z)}{2^l f(0)}
 \ge 2^{-3l}e^{-4q}\ge e^{-7q}.
\]
Normalize the minimum to a density on the marginal. Its density relative to
$f$ is bounded by $e^{7q}$. Complete the other coordinates by their original
conditional law and take magnitudes. Both operations preserve the upper bound
on relative densities. Reflection about $z$ and
$(|x_c|\wedge2z_c)+(|2z_c-x_c|\wedge2z_c)\ge2z_c$ prove the claim.
\end{proof}

\begin{lem}\label{orthlem}
Let $q\ge1$.
For $z\in K_{\kappa q}$ nonnegative and supported on at most $q$ coordinates, one has
\begin{equation}\label{orth}
 \nu\{y:y\ge\alpha z\}\ge e^{-r},\qquad
 \alpha=\frac{r}{(2\kappa+4)q},\qquad 0<r\le q.
\end{equation}
\end{lem}
\begin{proof}
Indeed on the magnitude marginal on the support of $z$, of dimension $l\le q$,
write the density as $c e^{-V_0}$ with $V_0(0)=0$ convex nondecreasing. The
density estimate in Lemma~\ref{density} on the signed marginal gives
$V_0(z)\le2\kappa q+2l\log 2$. Integrate on the image $x\mapsto\alpha z+(1-\alpha)x$ of
the positive orthant. The lower bound is $(1-\alpha)^l e^{-\alpha V_0(z)}$,
whose negative logarithm is at most
\[
 2l\alpha+\alpha(2\kappa q+2l\log 2)\le(2\kappa+4)q\alpha=r,
\]
using $\alpha\le1/2$. In particular the change of volume has been included.
For $z=0$ the assertion holds directly.
\end{proof}

\begin{lem}\label{seplem}
Let $B_1,B_2$ be measurable sets of magnitudes with
$\nu(B_1)\ge e^{-u}$ and $\nu(B_2)\ge e^{-v}$. There exist
$x\in B_1$ and $y\in B_2$ with positive coordinates such that
\begin{equation}\label{sep}
 \sum_c\left(\frac{\sqrt{x_c}-\sqrt{y_c}}{\sqrt{x_c}+\sqrt{y_c}}\right)^2
 \le u+v+1 .
\end{equation}
In particular at most $9(u+v+1)$ coordinates satisfy $y_c<x_c/4$.
\end{lem}
\begin{proof}
In positive square-root coordinates the density is proportional to
$\prod_c w_c \exp(-V_0(w^2))$ with the full potential. The exponential factor
is log-concave. For $a,b>0$ the exact identity
\[
 \log\frac{a+b}{2\sqrt{ab}}=-\frac12\log\left(1-\left(\frac{a-b}{a+b}\right)^2\right)
 \ge \frac12\left(\frac{a-b}{a+b}\right)^2
\]
gives the contribution of one coordinate. If \eqref{sep} fails, the midpoint
density is therefore at least $e^{(u+v+1)/2}$ times the geometric mean of the two
densities on the two transformed sets. The Pr\'ekopa--Leindler
inequality~\cite{Le,P73}, applied to the restrictions of the density
to these sets, would give
$1\ge e^{(u+v+1)/2}\sqrt{\nu(B_1)\nu(B_2)}\ge e^{1/2}$.
For $y_c<x_c/4$ the corresponding summand exceeds $1/9$.
\end{proof}

\section{An information integral and the lower bound}\label{reverse}
In this section $X$ is any centered log-concave vector, with no normalization.
Write $B=B_X(T,\rho)$. In sums over the first label $i$ we omit indices of zero
$\rho$-mass. The second label $j$ will range over the full list.

\begin{prop}\label{gain}
For $u>0$ define
\[
 \mathcal V(u)=\sup_{I\sim\rho,\,X\sim\mu}
   \big\{\E\ip{t_I}X-u I(I;X)\big\}.
\]
There are offsets $c_i$ for which the optimizer is given by the conditional
probabilities
\begin{equation}\label{gibbs}
 v_i(y)=\frac{\rho_i\exp((\ip{t_i}y-c_i)/u)}
                    {\sum_l\rho_l\exp((\ip{t_l}y-c_l)/u)} .
\end{equation}
If $I(u)$ denotes the mutual information of this coupling, then
$B=\int_0^\infty I(u)\dd u$.
\end{prop}
\begin{proof}
Minimize $\sum_i\rho_i c_i$ plus $u$ times the expected log denominator.
This expression is invariant under common shifts. It is coercive on
$\min c_i=0$, since the term with $c_i=0$ bounds the logarithmic part
in expectation from below by $u\log\min_{i:\rho_i>0}\rho_i$.
Differentiating at a minimizer gives $\E v_i(X)=\rho_i$.
For a competing conditional law $p(y)$ with $\E p_i(X)=\rho_i$,
expanding the relative entropy gives its objective as
\[
 \sum_i\rho_i c_i+u\E\log\sum_i\rho_i e^{(\ip{t_i}X-c_i)/u}
     -u\E\KL(p(X)\Vert v(X)).
\]
Thus $v$ is optimal and unique almost everywhere. As a supremum of affine functions, $\mathcal V$
is convex and $-I(u)$ is a subgradient at $u$. Its derivative is therefore
$-I(u)$ almost everywhere. We have
\[
 B-uH(\rho)\le\mathcal V(u)\le B,\qquad
 0\le \mathcal V(u)\le u\E\log\sum_i\rho_i e^{\ip{t_i}X/u}.
\]
The independent coupling gives the lower bound zero. The rightmost bound
uses the dual at zero offsets. Its integrand tends to
$\sum_i\rho_i\ip{t_i}X$ as $u\to\infty$ and is dominated by
$\max_i|\ip{t_i}X|$. Centering gives limit zero in expectation.
By integration on compact intervals and passage to the endpoints,
\[
 B=\int_0^\infty I(u)\dd u .\qedhere
\]
\end{proof}

\begin{prop}\label{interpolate}
Let $0<s<u$. For any law $Q$ of $(I,J)$ with $I\sim\rho$ and arbitrary
second marginal $\eta$ on $[m]$,
\[
 (1-\sqrt{s/u})I(u)\le I_Q(I;J)+\E_Q D((t_I-t_J)/s).
\]
\end{prop}
\begin{proof}
We may assume that the right side is finite. We use only columns of
positive $\eta_j$, which can include indices with $\rho_j=0$.
For $Q_{ij}>0$ put
$p_{i|j}=Q_{ij}/\eta_j$, $h_{ij}=(t_i-t_j)/s$, and let $\alpha_{ij}$ be the
corresponding tilted law. Work only on active entries. Write
$M_0=I_Q(I;J)$, $A=\E_Q D(h_{IJ})$ and let $K$ be the conditional information
$I(I;X_0\mid J)$ when $X_0\mid i,j\sim\alpha_{ij}$. For each fixed $j$, let
\[
 f_{ij}(x)=\log p_{i|j}+\ip{h_{ij}}x-\Lambda(h_{ij}),\qquad
 g_{ij}(y)=\log\rho_i+(\ip{t_i-t_j}y-c_i)/u .
\]
Normalize $e^{f_{ij}}$ among its active labels. The resulting
$w^0_{i|j}(x)$ is the posterior probability of $i$ given $(X_0,J)=(x,j)$.
Normalizing $e^{g_{ij}}$ over the support of $\rho$ gives $v_i(y)$ from \eqref{gibbs}, since
$-\ip{t_j}y/u$ is common to the entire column.

Set $r=\sqrt{s/u}$ and $\theta=r/(1+r)$. The function
$\theta f_{ij}(x)+(1-\theta)g_{ij}(y)$ depends only on
$z=(1-\theta)x+\theta y$, since its linear part is $\ip{t_i-t_j}z/\sqrt{su}$.
Normalize its exponential over the active set to get $w_{i|j}(z)$. H\"older on the denominator gives
\[
 w_{i|j}(z)\ge (w^0_{i|j}(x))^\theta v_i(y)^{1-\theta}.
\]
The second sum in H\"older may be increased from active labels to the support of $\rho$.
The spatial weights in $z$ are reversed relative to the powers on the right.
Since $\theta/(1-\theta)=r$, applying Pr\'ekopa--Leindler to the endpoint functions
$(w^0_{i|j})^r,v_i^{1/r}$, with the log-concave reference density included, gives
\[
 m_{i|j}:=\int w_{i|j}\dd\mu\ge
 \left(\int (w^0_{i|j})^r\dd\mu\right)^{1-\theta}
 \left(\int v_i^{1/r}\dd\mu\right)^\theta .
\]
Let $\mu_i=v_i\mu/\rho_i$. Taking logarithms and using
$\log\int e^\varphi\dd\mu\ge\int\varphi\dd\beta-\KL(\beta\Vert\mu)$
at $\beta=\alpha_{ij}$ and $\beta=\mu_i$ yields
\[
 \log m_{i|j}\ge
 \theta\int\log w^0_{i|j}\dd\alpha_{ij}
 +(1-\theta)\int\log v_i\dd\mu_i
 -(1-\theta)D(h_{ij})-\theta\KL(\mu_i\Vert\mu).
\]
To check integrability, for at most $m$ affine functions $a_l$
and $p_i=e^{a_i}/\sum_l e^{a_l}$ we have
\[
 0\le-\log p_i(x)\le \log m+\max_l(a_l(x)-a_i(x))
 \le C_{i}(1+\|x\|_2),
\]
where the constant can depend on the functions. The tilted laws have finite
first moments and $\mu_i\le\mu/\rho_i$. All posterior logarithms used
above are therefore integrable under their respective laws.

Averaging $\log m_{i|j}$ with weights $Q_{ij}$ gives
\[
 -H(\rho)+M_0-\sum_j\eta_j\KL(p_{\cdot|j}\Vert m_{\cdot|j})
 \le -H(\rho)+M_0 .
\]
In the lower bound for this average the mean of the first log posterior is $-H(I\mid J,X_0)$,
equal to $-H(\rho)+M_0+K$. The second mean log posterior is $-H(\rho)+I(u)$,
and $\sum_i\rho_i\KL(\mu_i\Vert\mu)=I(u)$. Substitution and cancellation give
\[
 (1-2\theta)I(u)+\theta K\le(1-\theta)(M_0+A),
 \qquad (1-r)I(u)+rK\le M_0+A .
\]
The second inequality follows from the first by division by $1-\theta$.
Dropping $rK\ge0$ proves the proposition.
\end{proof}

\begin{proof}[Proof of the lower bound in Theorem~\ref{main}]
Take $\eta=\rho$ in Proposition~\ref{interpolate}, minimize over $Q$ and
set $u=9s/4$. Thus $R(s)\ge I(9s/4)/3$. By Proposition~\ref{gain},
\[
 \cost(T,\rho)\ge\tfrac13\int_0^\infty I(9s/4)\dd s
 =\tfrac4{27} B_X(T,\rho).\qedhere
\]
\end{proof}

\section{An area test for the upper bound}\label{area}
From here through Section~\ref{prior}, $X$ is unconditional and log-concave
with the normalization of Section~\ref{basic}. We discard labels of zero
$\rho$-mass, which does not change $B_X(T,\rho)$ or $\cost(T,\rho)$ and can
only decrease $W_X(T)$. For the width formula in Section~\ref{one}
we return to the full list.

We will use pair laws which need not arise from partitions. Write
\[
 \chi(Q)=\sum_{ij}\frac{Q_{ij}^2}{\rho_i\rho_j}.
\]
It is the squared $L^2$ norm of the density relative to the independent prior.
A pair respects a partition if both labels belong to the same cell almost surely.

\begin{lem}[Testing the area]\label{test}
Put $W=W_X(T)$. Suppose there is a constant $C_0$ with the following
property. For every sequence $(\pp_q)_{q\in\Q}$ of partitions of the
labels satisfying $|\pp_q|\le e^{3q}$ there exists a sequence
$(Q_q)_{q\in\Q}$ in $\Pi(\rho,\rho)$ such that $Q_q$ respects $\pp_q$ and
\begin{equation}\label{criterion}
 \chi(Q_q)\le e^{C_0 q},\qquad
 \sum_{q\in\Q}\E_{Q_q}\Delta_{\kappa q}(t_I-t_J)\le C_0 W .
\end{equation}
Then $\cost(T,\rho)\le C(C_0)W$.
\end{lem}
\begin{proof}
Assume $W>0$, since otherwise all scores agree. For $Z=\ip{t_i-t_j}X$,
$\E|Z|\le2W$ by taking two rows. The log-concave survival of $|Z|$ and Markov's
inequality give $\Prob(|Z|>4uW)\le2^{-u}$ for $u\ge1$. With $s_*=32W$ this gives
$s_*\Lambda((t_i-t_j)/s_*)\le CW$. Testing the independent coupling and using \eqref{persp} gives
\[
 \int_{s_*}^\infty R(s)\dd s
 \le \sum_{i,j}\rho_i\rho_j G_{s_*}(t_i-t_j)\le CW.
\]

At $s_n=2^{-n}s_*$ for $n\ge1$, the optimal coupling matrix has entries
\begin{equation}\label{sink}
\begin{split}
 P_{ij}&=\rho_i\rho_j\exp(z_i(n)+z_j(n)-D((t_i-t_j)/s_n)),\\
 R(s_n)&=2\sum_i\rho_i z_i(n).
\end{split}
\end{equation}
Minimize the sum of the displayed entries minus $2\sum_i\rho_i z_i(n)$ over the
weights. Indeed this function is bounded below by
$\sum_i(\rho_i^2 e^{2z_i}-2\rho_i z_i)$, a sum of coercive functions. Each finite-cost exponential
is convex, and the diagonal terms give strict convexity. Symmetry gives both
marginals by differentiation, and relative entropy to $P$ proves optimality even
with forbidden entries. More explicitly, on the finite entries we have
$\log(P_{ij}/(\rho_i\rho_j))=z_i(n)+z_j(n)-D((t_i-t_j)/s_n)$.
The objective of any feasible finite-cost coupling $Q$ is therefore
$2\sum_i\rho_i z_i(n)+\KL(Q\Vert P)$. The diagonal coupling always has finite cost.

Here the hypothesis holds with one $C_0$ for \emph{all} allowed choices of the
partitions. Fix $\tau=C_0+\kappa+11$ after choosing $C_0$. For each $q$ let $r_i(q)$ be the largest $s_n$ with
$n\le q$ and $z_i(n)>\tau q$, or zero if none. Partition according to $r_i(q)$.
There are at most $q+1$ cells. The elementary bound
$z\le \tau+2\tau\sum_{q\in\Q}q\ind_{\{z>\tau q\}}$ and monotonicity of $R$ give
\[
 \int_0^{s_*}R(s)\dd s\le\sum_{n\ge1}s_nR(s_n)
 \le C\tau\left(s_*+\sum_q q\sum_i\rho_i r_i(q)\right).
\]
Indeed $\sum_{n>q}s_n=2^{-q}s_*$ and $\sum_q q2^{-q}<\infty$.
For $n\le q$ the retained scales sum to at most twice their largest member.

If $r_i(q)=r_j(q)=s_n>0$ and $D((t_i-t_j)/s_n)\le \kappa q$,
then $P_{ij}\ge\rho_i\rho_j e^{(2\tau-\kappa)q}$ at this $n$.
Summing first at each $n$ and then over $n\le q$ bounds the independent mass of
these pairs by $q e^{-(2\tau-\kappa)q}$. The pair from \eqref{criterion} thus assigns
them probability at most
\[
 e^{C_0q/2}\sqrt{q e^{-(2\tau-\kappa)q}}\le e^{-3q}.
\]
It is supported on common cells, so for every remaining pair at a positive scale
$q r_i(q)\le 2\Delta_{\kappa q}(t_i-t_j)/\kappa$ by \eqref{cross}. Hence
\[
 \sum_q q\sum_i\rho_i r_i(q)\le
 s_*\sum_q q e^{-3q}+\frac2\kappa\sum_q\E_{Q_q}\Delta_{\kappa q}(t_I-t_J).
\]
The right side is bounded by $C(C_0)W$, as required.
\end{proof}

\section{The regular part and the positive process}\label{decomp}
For a finite set $A$ write $b(A)=\E\max_{a\in A}\ip a\ve$ and
$g(A)=\E\max_{a\in A}\ip aG$, with $G$ a standard Gaussian vector.
We use two classical results in the following forms.

\begin{thm}[Bednorz--Lata{\l}a {\cite[Theorem~1.1, p.~1169]{BL}}]\label{bern}
For every finite $A\subset\R^d$ there are finite sets $A_1,A_2$ with
$A\subseteq A_1+A_2$, $\sup_{a\in A_1}\|a\|_1\le C b(A)$ and $g(A_2)\le C b(A)$.
\end{thm}

\begin{thm}[Fernique--Talagrand {\cite{Fer,T87,T14}}]\label{gauss}
For a finite $G_0\subset\R^d$ there exist nested partitions $\mathcal A_n$
of $G_0$ with $\mathcal A_0=\{G_0\}$, $|\mathcal A_n|\le 2^{2^n}$ and
\[
 \sup_{x\in G_0}\sum_{n\ge0}2^{n/2}
 \operatorname{diam}_2\mathcal A_n(x)\le Cg(G_0),
\]
where $\mathcal A_n(x)$ is the cell of $x$.
\end{thm}

In Theorem~\ref{bern} one can always retain just the components of a
single chosen decomposition for each point and project onto the original
coordinates. For Theorem~\ref{gauss} see also~\cite[p.~1168, (1)]{BL}
and the definition of $\gamma_2$ there. We may take the partitions
to be singletons from some level on.

\begin{lem}[Centered magnitudes {\cite[Theorem~1.2(i)]{B}}]\label{magnitudes}
For every finite $A\subset\R^d$,
\begin{equation}\label{symm}
 \E\max_{a\in A}\ip a{Y-\E Y}\le C W_X(A).
\end{equation}
Also $W_X(|A|)\le W_X(A)$, where $|A|=\{|a|:a\in A\}$.
\end{lem}
\begin{proof}
We include the proof. A coordinatewise contraction of the entries does
not increase Bernoulli width. Indeed, condition on all signs except
one. With $\alpha_a$ the fixed contribution, the resulting conditional
expectation after a $1$-Lipschitz map $\varphi$ in coordinate $c$ is
\[
 \tfrac12\max_{a,a'\in A}
 \big(\alpha_a+\alpha_{a'}+\varphi(a_c)-\varphi(a'_c)\big).
\]
Replacing the last difference by $|a_c-a'_c|$ gives the original
conditional expectation, since $a$ and $a'$ can be interchanged.
Apply this with the absolute value map conditional on $Y$ to obtain
$W_X(|A|)\le W_X(A)$. We also use the resulting monotonicity of
$b(y\odot A)$ in each $y_c\ge0$. For related contraction inequalities
see~\cite[Theorem~4.12]{LT}.

Take a copy $Y'$ independent of $Y$, put $H=(\sqrt Y+\sqrt{Y'})/2$ and
$Z=(\sqrt Y-\sqrt{Y'})/(\sqrt Y+\sqrt{Y'})$ componentwise. Write the density of $Y$
on the positive orthant as $ce^{-V_0(y)}$ with $V_0$ convex and nondecreasing in
each coordinate by unconditionality. Given $H=h$, the density of $Z$ is proportional to
\[
 \prod_c(1-z_c^2)\,
 \exp\{-V_0(h^2\odot(1+z)^2)-V_0(h^2\odot(1-z)^2)\},\qquad |z_c|<1 .
\]
Indeed the inverse in one coordinate is
$(y,y')=(h^2(1+z)^2,h^2(1-z)^2)$ with absolute Jacobian $8h^3(1-z^2)$.
The conditional density is invariant under simultaneous reversal of all signs of $z$.
The two compositions are convex and $(-\log(1-z^2))''\ge2$.
Thus the density has the form $e^{-\|z\|_2^2}k_h(z)$ with $k_h$ even log-concave.
If
$B_h(u)=\int e^{-\|z-u\|_2^2}k_h(z)\dd z$, then $B_h$ is even and log-concave by
Pr\'ekopa's theorem. Completing the square gives, for almost every $h$,
\[
 \E[e^{\ip vZ}\mid H=h]=e^{\|v\|_2^2/4}\frac{B_h(v/2)}{B_h(0)}
 \le e^{\|v\|_2^2/4}.
\]

We spell out the comparison used conditionally on $H$. Suppose a centered
vector $Z$ satisfies this transform bound and $\|Z\|_\infty\le1$ almost
surely. Apply Theorem~\ref{bern} to a finite set $S$. Its first component
contributes at most $Cb(S)$ to the expected supremum. For the second,
choose one representative of every cell in Theorem~\ref{gauss}.
Each increment $w$ between the representatives at levels $n-1,n$ has
length at most the parent diameter. If $w\ne0$, then
\[
 \Prob\{|\ip wZ|>z2^{n/2}\|w\|_2\}\le 2e^{-z^2 2^n}.
\]
There are at most $2^{2^n}$ such increments at level $n$. Summing these
bounds over $n\ge1$ and integrating for $z\ge2$ gives a numerical bound
for the expectation of the largest normalized increment. The initial
representative has mean score zero. Summing along the partitions now gives
$\E\max_{a\in S}\ip aZ\le Cb(S)$.

Apply this conditionally to $S=h^2\odot A$. Jensen's inequality introduces
$Y'$ in place of $\E Y$. Since $Y-Y'=4H^2\odot Z$ and
$H^2\le(Y+Y')/2$, contraction and convexity give
\[
 \E\max_{a\in A}\ip a{Y-\E Y}
 \le4C\E b(H^2\odot A)\le4C\E b(Y\odot A).
\]
The last expectation equals $W_X(A)$.
\end{proof}

For a list $V$ put $M=P_X(V)$. Then $\|v_i\|_1\le M$ by the normalization.
For $q\in\Q$ write $\Theta_q(v)=\sqrt q\,\|v\|_2+q\|v\|_\infty$.
By \eqref{small} and \eqref{markov}, for $z\ge1$ we have
$A_{\kappa q}\le2048\,\Theta_q$ and
$\Prob\{|\ip vX|>33z\Theta_q(v)\}\le2e^{-zq}$.

\begin{lem}\label{split}
There are $t_i=u_i+v_i$ and approximants $u_i(q)$ taking at most $2^q$ values at
order $q$, such that
\begin{equation}\label{splitest}
 P_X(V)+\sup_i\sum_{q\in\Q}\Theta_q(u_i-u_i(q))\le C W_X(T).
\end{equation}
\end{lem}
\begin{proof}
Choose $t_i=a_i+g_i$ by Theorem~\ref{bern}, and apply
Theorem~\ref{gauss} to the finite set $\{g_i:1\le i\le m\}$.
Writing $C_n(i)$ for the cell of $g_i$ gives precisely
\[
 \max_i\|a_i\|_1+\sup_i\sum_{n\ge0}2^{n/2}\operatorname{diam}_2 C_n(i)
 \le C b(T).
\]
Repeated values cause no difficulty since the partitions pull back to labels.
\lead{Clipping the increments.}
Use one representative $g_i(n)$ per cell and set
$w_{i,n}=g_i(n)-g_i(n-1)$ for $n\ge1$. Both points are in $C_{n-1}(i)$, so
\[
 \sum_{n\ge1}2^{n/2}\|w_{i,n}\|_2
 \le\sqrt2\sum_{n\ge0}2^{n/2}\operatorname{diam}_2 C_n(i)\le C b(T).
\]
Clip every coordinate of $w=w_{i,n}$ to absolute value $\|w\|_2/\sqrt{2^n}$.
For the clipped part $c_{i,n}$,
\[
 \Theta_{2^n}(c_{i,n})+\|w-c_{i,n}\|_1\le 3\sqrt{2^n}\|w\|_2 .
\]
Indeed the two terms in $\Theta$ cost at most $\sqrt{2^n}\|w\|_2$ each. At a positive
threshold $l$ use $(|w_c|-l)_+\le w_c^2/l$ for the discarded part.
A zero increment requires no clipping.
Let $u_i$ equal the common initial representative plus all clipped increments,
$v_i=t_i-u_i$, and $u_i(2^k)$ the corresponding partial sum through level $k$.
This partial sum is constant
on each level-$k$ cell, since the partitions are nested. For $n>k$,
$\Theta_{2^k}(c_{i,n})\le2^{(k-n)/2}\Theta_{2^n}(c_{i,n})$. Geometric summation gives the
second term in \eqref{splitest} bounded by $Cb(T)$, and $\max_i\|v_i\|_1\le Cb(T)$.
Also $b(T)\le W_X(T)$ by Jensen in $Y$. By \eqref{small} and \eqref{markov}, the maximum
of $|\ip{c_{i,n}}X|/\Theta_{2^n}(c_{i,n})$ over nonzero increments has expectation bounded by a numerical constant. Indeed there are at most $2^{2^n}$ increments at level $n$ and the
tail at $Cz$ is at most $2e^{-z2^n}$ for each when $z\ge1$. Thus
the union bound gives $\sum_{n\ge1}2\exp[-(z-\log2)2^n]$, integrable on
$z\ge 2$. The common initial vector has mean score zero. Summing along the path
and taking expectations gives $W_X(U)\le Cb(T)$. By symmetry,
$W_X(V)\le W_X(T)+W_X(-U)\le CW_X(T)$.

Finally Lemma~\ref{magnitudes}, applied to the absolute rows, gives
\[
 P_X(V)\le\max_i\|v_i\|_1+C W_X(|V|)\le C W_X(T).\qedhere
\]
\end{proof}

The remaining estimate for the positive process will be proved in
Sections~\ref{frequent}--\ref{join}.
\begin{prop}[Positive process estimate]\label{positive}
Let $C_1\ge0$. For any $V$, $\rho$ and sequence $(\pp_q)_{q\in\Q}$ of partitions
with $\log|\pp_q|\le C_1q$, there is a sequence $(Q_q)_{q\in\Q}$ in
$\Pi(\rho,\rho)$ with $Q_q$ respecting $\pp_q$ and
\begin{equation}\label{positiveineq}
 \chi(Q_q)\le e^{C q},\qquad
 \sum_{q\in\Q}\E_{Q_q}\Delta_{\kappa q}(v_I-v_J)\le C P_X(V),
\end{equation}
where $C$ depends only on $C_1$.
\end{prop}

\begin{prop}\label{widthbound}
For every finite list $T$ and every $\rho$, $\cost(T,\rho)\le C W_X(T)$.
\end{prop}
\begin{proof}
Assuming Proposition~\ref{positive}, intersect the partitions of
Lemma~\ref{test} with the
records of $u_i(q)$ from Lemma~\ref{split}. The logarithm of the new cell count is at most $(3+\log2)q$, so we can take $C_1=4$. Apply Proposition~\ref{positive} with these partitions.
On each sampled pair the two approximants agree. With $\delta_i=u_i-u_i(q)$,
\[
 \Delta_{\kappa q}(t_I-t_J)\le\Delta_{\kappa q}(v_I-v_J)
              +2A_{\kappa q}(\delta_I)+2A_{\kappa q}(\delta_J).
\]
Since $A_{\kappa q}\le2048\,\Theta_q$ by the explicit estimates in Section~\ref{basic},
the two prescribed marginals and \eqref{splitest} prove \eqref{criterion}
for the original rows. Thus $\cost(T,\rho)\le C W_X(T)$ for every list and prior.
Section~\ref{prior} returns to $B_X(T,\rho)$.
\end{proof}

\section{Frequent coordinate sets}\label{frequent}
Fix $V,\rho,\pp_q$ as in Proposition~\ref{positive}, write $M=P_X(V)>0$, and keep
$S_q(i)$ from Lemma~\ref{tails}. The case $M=0$ follows by independent resampling
in the prescribed cells, which gives $\chi(Q_q)=|\pp_q|$ and zero distortion.
For a finite nonempty family $\F$ of sets put
\[
 [\F]_\theta=\{E:\text{some }\lambda\in\co\{\ind_F:F\in\F\}
                  \text{ satisfies }\lambda_c\ge\theta\text{ on }E\},
 \qquad 0<\theta\le1.
\]
We use the following counting observation.

\begin{lem}\label{count}
If all sets in $\F$ have size at most $m_0\ge1$, then
\[
 \log |[\F]_{1/2}|\le 6m_0+2\log|\F|,\qquad
 \log |[\F]_\theta|\le 12\theta^{-1}(m_0+\log|\F|).
\]
\end{lem}
\begin{proof}
First suppose $\theta=1/2$. Every $E$ has size at most $2m_0$ by adding the covering
probabilities. Fix a length $n$ and write $N$ for the number of such sets of size $n$.
Suppose $N>0$ and regard them as increasing words with the uniform distribution.
For a word $E$ let $a_E(c)$ be minus the logarithm of the conditional probability of
letter $c$ given its prefix. Multiplication along the word gives
$\sum_{c\in E}a_E(c)=\log N$. Averaging over a covering mixture for $E$ gives at least
one $F\in\F$ with $\sum_{c\in E\cap F}a_E(c)\ge(\log N)/2$.

For a fixed $F$ we have
\[
 \sum_E\exp\left(-\sum_{c\in E\setminus F}a_E(c)\right)\le 2^{m_0+n}.
\]
Indeed specify the subset of $F$ occurring and its positions in the word. The
corresponding letters are forced in increasing order. At other positions follow the
conditional prefix probabilities. If a forced transition is impossible discard the path.
For each fixed instruction the products on the left sum to at most one.
On summing over $F$ each $E$ contributes at least $N^{-1/2}$ by the preceding
paragraph. Thus $\sqrt N\le|\F|2^{3m_0}$. Sum over at most $2m_0+1$ lengths and use
$6m_0\log2+\log(2m_0+1)\le6m_0$.

For arbitrary $\theta$ let $n_0=\lceil 1/\theta\rceil$ and let $\F'$ be the
family of all unions of $n_0$ members of $\F$. For each $E\in[\F]_\theta$ draw
$n_0$ independent sets from its own covering mixture. Each $c\in E$ belongs to their
union with probability at least $1-(1-\theta)^{n_0}\ge1-e^{-1}>1/2$.
The union law witnesses $E\in[\F']_{1/2}$. The family $\F'$ is common to all $E$,
even though the probabilities used to cover them can differ. The half-threshold
bound with $n_0m_0$ and $|\F|^{n_0}$ proves the result since $n_0\le2/\theta$.
\end{proof}

\subsection{Frequent sets}
For $q\in\Q$ and $k=0,1,\ldots$ set
\begin{equation}\label{freq}
 r=r_{qk}=2^{-k/2}q,\qquad
 \F_{qk}=\{F: |F|\le 200r,\quad \rho\{i:F\subseteq S_q(i)\}\ge e^{-1000r}\}.
\end{equation}
For $r<1$ replace $\F_{qk}$ by $\{\varnothing\}$. Define $\U_q$ as the family of unions of one
set from each $[\F_{qk}]_{1/2}$. These families are downward closed and include
the empty set. Their purpose is to allow a separate choice for each fractional
level $k$ at a total of $\exp(O(q))$ choices.

\begin{lem}\label{freqcount}
We have
$\log|\F_{qk}|\le1200(1+k)r$, $\log|[\F_{qk}]_{1/2}|\le3600(1+k)r$,
and $\log|\U_q|\le50000q$.
\end{lem}
\begin{proof}
For $r\ge1$, counting subsets of the heads under the original label law gives
\[
 e^{-1000r}|\F_{qk}|\le
 \sum_{F\in\F_{qk}}\rho\{i:F\subseteq S_q(i)\}
 \le\sum_{\ell\le\min(q,200r)}\binom q\ell .
\]
When $200r\ge q$, the last sum is at most $2^q$. Otherwise put $x=200r/q$.
The sum is at most $x^{-200r}(1+x)^q\le (eq/(200r))^{200r}$.
In both cases we get
\[
 \log|\F_{qk}|\le1200(1+k)r,\qquad
 \log|[\F_{qk}]_{1/2}|\le3600(1+k)r .
\]
The latter inequality uses the first bound of Lemma~\ref{count}. For $r<1$ the
families have just one member each. Since $\sum_{k\ge0}(1+k)2^{-k/2}=(1-2^{-1/2})^{-2}<12$,
\[
 \log|\U_q|\le 50000q .
\]
All counts are independent of $d$ and of the smallest label probability.
\end{proof}

\subsection{The upper radius and the partition of the labels}
For each row choose an actual minimizing set $E_q(i)\subseteq S_q(i)$ in
\[
 U_q(i)=\min_{E\in\U_q} A_{\kappa q}\big((v_i)_{S_q(i)\setminus E}\big).
\]
We can take the minimizer inside the head by downward closure of $\U_q$. Break
ties deterministically. Write
\[
 R_q(i)=\bigcup_{p\in\Q:p\le q}E_p(i),\quad
 B_p(i)=E_p(i)\setminus\bigcup_{l\in\Q:l<p}E_l(i),\quad
 h_i=h_{iq}=(v_i)_{S_q(i)\setminus R_q(i)}.
\]
We have $R_q(i)\subseteq S_q(i)$ by nesting of the heads, and
$A_{\kappa q}(h_i)\le U_q(i)$ by contraction. The first occurrence sets $B_p(i)$ are
disjoint and $|B_p(i)|\le p$.

At order $q$ form a partition $\mc_q$ by recording the prescribed cell in $\pp_q$,
the sets $E_p(i)$ for $p\le q$ and the coefficient codes of Section~\ref{codepage}
on $B_p(i)$ at the \emph{current} precision $q$. The sets determine the positions
and their order before the coefficient codes are used. With $a=C_1+101000$ we have
\begin{equation}\label{pre}
 \log|\mc_q|\le C_1q+50000\sum_{p\le q}p+21q\le aq.
\end{equation}
Let $\widehat v_i(q)$ be the sum of the rounded vectors. It is constant in each cell.
With $e_{ipq}$ denoting the error on $B_p(i)$, one has
\[
 v_i=h_i+\widehat v_i(q)+(v_i)_{S_q(i)^c}+\sum_{p\le q}e_{ipq}.
\]
Define
\[
 e_{iq}=A_{\kappa q}((v_i)_{S_q(i)^c})+\sum_{p\le q}A_{\kappa q}(e_{ipq}).
\]
\begin{lem}\label{cellerror}
If $i,j$ are in the same cell of $\mc_q$, then
\[
 A_{\kappa q}((v_i-v_j)-(h_i-h_j))\le e_{iq}+e_{jq},\qquad
 \sup_i\sum_q e_{iq}\le (8320+19000)M.
\]
\end{lem}
\begin{proof}
The first bound follows by subtraction since the recorded vector is constant
on the cell. The second follows from \eqref{tail} and the accumulated error
estimate after Lemma~\ref{codelem}, using disjointness of the sets $B_p(i)$.
\end{proof}

\section{The lower radius and a pair from a common observation}\label{pairs}
Fix $b=a+100$ with $a$ from \eqref{pre}. Put
\[
 \G_q=\{F:|F|\le q,\quad \rho\{i:F\subseteq S_q(i)\}\ge e^{-bq}\}.
\]
The counting argument of Lemma~\ref{freqcount} gives $|\G_q|\le2^qe^{bq}$.

\begin{lem}\label{minimax}
For $p>0$, a vector $h$ and a finite family $\F$ containing the empty set, we have
\begin{align}
 &\max_{z\in K_p,\ z\ge0}\min_{F\in\F}
       \sum_c |h_c|z_c(1-\gamma\ind_F(c))\notag\\
 &\hspace{12mm}=\min_{\lambda\in\co\{\ind_F:F\in\F\}}
      A_p\big(|h|\odot(1-\gamma\lambda)_+\big),\qquad \gamma\ge1. \label{game}
\end{align}
A maximizer on the left can be chosen with support in $\supp h$.
\end{lem}
\begin{proof}
For a fixed $z$ the minimum over the finite family agrees with the minimum over
its convex hull of indicators. The two domains are compact and convex, and the
payoff is affine in each variable. Apply the minimax theorem~\cite{Sion}. For fixed
$\lambda$ set the coordinates with negative coefficient to zero, which is permitted
in $K_p$. The supremum over nonnegative $z$ of the remaining positive linear form
is its support function. Both extrema are attained.
Setting $z_c=0$ outside $\supp h$ leaves the payoff unchanged.
\end{proof}

Define $L_q(i)$ by \eqref{game} for $h=h_{iq}$, $p=q$, $\F=\G_q$ and $\gamma=2$.
We have $0\le L_q(i)\le A_q(h_i)\le U_q(i)$ by testing $z=0$ for the lower bound
and the empty set for the upper bound. Choose a maximizing $z_i\ge0$ supported
on $\supp h_i$. Then
\[
 L_q(i)=\ip{|h_i|}{z_i}-2\max_{F\in\G_q}\sum_{c\in F}|h_{ic}|z_{ic}.
\]
This choice is made before the random pair is sampled. The factor two allows
a pointwise estimate for the overlap after clipping both endpoint scores.

\begin{lem}\label{pairlemma}
There exists a pair $Q_q$ respecting $\mc_q$ with both marginals $\rho$ and
$\chi(Q_q)\le e^{(a+7)q}$ such that
\begin{equation}\label{low}
 \E_{Q_q}A_{\kappa q/2}(h_I-h_J)
 \ge 2\sum_i\rho_i L_q(i)-CMq e^{-4q}.
\end{equation}
\end{lem}
\begin{proof}
\textit{Step 1. The posterior pair.}
Choose a cell $C$ of $\mc_q$ with probability $w=\rho(C)$ and write
$\pi=\rho(\cdot\mid C)$. In this cell draw $I\sim\pi$ and
$Y'\mid I=i\sim\nu_{z_i}$. Let $f_i=\dd\nu_{z_i}/\dd\nu$ and
$m_C=\sum_{i\in C}\pi_i f_i$. Conditional on $Y'=y$, draw $J$ independently
of $I$ with probabilities $\pi_j f_j(y)/m_C(y)$. The set $m_C=0$ has
zero observation probability and all quotients below are set to zero there.
The conditional joint law is
\[
 \Prob(I=i,J=j,Y'\in\dd y\mid C)
 =\pi_i\pi_j\frac{f_i(y) f_j(y)}{m_C(y)}\,\nu(\dd y).
\]
In particular $(I,Y')$ and $(J,Y')$ have the same law, including after averaging
over cells. The resulting pair $Q_q$ respects $\mc_q$ and has both marginals $\rho$.

Write $k_C(i,j)=\int f_i f_j/m_C\,\dd\nu$. Using Jensen with probability
$f_i\dd\nu$, then summing in $i$, gives
\begin{align*}
 \sum_{i,j\in C}\pi_i\pi_j k_C(i,j)^2
 &\le\sum_{i,j\in C}\pi_i\pi_j\int f_i(f_j/m_C)^2\dd\nu\\
 &=\int_{\{m_C>0\}}\frac{\sum_j\pi_j f_j^2}{m_C}\dd\nu\le e^{7q}.
\end{align*}
Here we used $0\le f_j\le e^{7q}$. For $i,j\in C$, $Q_q(i,j)=w\pi_i\pi_j k_C(i,j)$
while $\rho_i\rho_j=w^2\pi_i\pi_j$. The two powers of $w$ cancel in the squared
density integral, so
\[
 \chi(Q_q)=\sum_{C\in\mc_q}\sum_{i,j\in C}\pi_i\pi_j k_C(i,j)^2
 \le|\mc_q|e^{7q}\le e^{(a+7)q}.
\]

\lead{Step 2. Rare intersections under the full prior.}
Let $O=S_q(I)\cap S_q(J)$. First take $I,J$ independent with law $\rho$.
For fixed $I=i$ there are at most $2^q$ possible intersections. If a candidate
$F\subseteq S_q(i)$ lies outside $\G_q$, then the event $O=F$ requires
$F\subseteq S_q(J)$, which has probability less than $e^{-bq}$. It follows that
\begin{align*}
 Q_q\{O\notin\G_q\}
 &\le\sqrt{\chi(Q_q)}\sqrt{(\rho\otimes\rho)\{O\notin\G_q\}}\\
 &\le\exp\left(\frac{a+7+\log2-b}{2}\,q\right)
 \le e^{-46q}.
\end{align*}
The comparison is with the full product prior. The factor $|\mc_q|$ has already
been included in $\chi(Q_q)$, and $b=a+100$ suffices for every $a$.

\lead{Step 3. A high score tested inside each cell.}
We need the bound
\begin{equation}\label{typ}
 \ip{|h_I-h_J|}{Y'}\le A_{128q}(h_I-h_J)
\end{equation}
except on a set of small probability in the joint experiment. For fixed $i,j$
let $w=h_i-h_j$. The event $\ip{|w|}Y>A_{128q}(w)$ under $\nu$ has probability
at most $2^{2q}e^{-128q}$. Indeed $|\supp w|\le 2q$ and independent signs can
align every term with probability at least $2^{-2q}$. Use \eqref{markov}.

In any given cell the marginal of $Y'$ is $m_C\dd\nu$. Consequently
\[
 \Prob\{m_C(Y')<e^{-6q}\mid C\}
 =\int_{\{m_C< e^{-6q}\}}m_C\dd\nu\le e^{-6q}.
\]
On the complement, the density of the triple relative to
$\pi\otimes\pi\otimes\nu$ is bounded by $e^{(7+7+6)q}$. Apply the fixed-pair
bound and sum with the weights $\pi_i\pi_j$. We obtain
\[
 \Prob\{\eqref{typ}\text{ fails}\mid C\}
 \le e^{-6q}+\exp\{-(108-2\log2)q\}\le e^{-6q}+e^{-106q}.
\]
This bound is averaged with weights $\rho(C)$, so there is no further factor
$|\mc_q|$. Combining the last two steps bounds the probability of either exception by
$e^{-46q}+e^{-6q}+e^{-106q}\le 2e^{-6q}$.

\lead{Step 4. Subtracting the overlap.}
Put $Z_i=\ip{|h_i|}{Y'\wedge2z_i}$ and
$P_i=2\max_{F\in\G_q}\sum_{c\in F}|h_{ic}|z_{ic}$.
On the good event, outside $O$ at most one of $h_I,h_J$ is nonzero
in each position. We may therefore discard $O$ from the left side of \eqref{typ}
and clip the two remaining scores separately. The discarded part of the clipped
score for endpoint $i$ is at most $P_i$, since $O\in\G_q$. This proves
\[
 A_{128q}(h_I-h_J)\ge Z_I-P_I+Z_J-P_J .
\]
On the exceptional event use nonnegativity on the left and
$Z_i\le 2 A_q(h_i)\le82qM$ on the right. Thus the loss in expectation is at most
$328qM e^{-6q}$. For the full expectations, Lemma~\ref{reflect} gives
$\E[Z_I-P_I\mid I=i]\ge\ip{|h_i|}{z_i}-P_i=L_q(i)$.
The identity of the two endpoint laws with the observation proves the same
estimate for $J$. This proves \eqref{low}, with the stronger error just given.
\end{proof}

\begin{cor}\label{radiusred}
For the pairs constructed in Lemma~\ref{pairlemma},
\begin{equation}\label{red}
 \sum_q\E_{Q_q}\Delta_{\kappa q}(v_I-v_J)
 \le CM+2\sum_q\E_\rho[U_q(I)-L_q(I)] .
\end{equation}
\end{cor}
\begin{proof}
Since $A_{\kappa q}(h_I-h_J)\le U_q(I)+U_q(J)$, subtract \eqref{low} and restore
the actual rows by \eqref{pert}. The two endpoint errors cost at most
$4\sum_i\rho_i e_{iq}$ per order. Sum over $q$ and apply Lemma~\ref{cellerror}.
\end{proof}

For $q$ sufficiently large, $e^{-1000q}\le\min_i\rho_i$. Then every $S_q(i)$
belongs to $\F_{q0}$ and hence to $\U_q$. Thus $0\le L_q(i)\le U_q(i)=0$ for
these orders. In particular there will be no terminal term at infinity.

\section{Simultaneous positive scores}\label{acquire}
Fix an integer $k\ge0$ and a constant $C_2\ge0$.
Suppose that $J_q(i)\subseteq S_q(i)$ are arbitrary, with
\begin{equation}\label{Jcount}
 \log|\{J_q(i):i\le m\}|\le C_2\,2^k q .
\end{equation}
Use $\F_{qk}$ from \eqref{freq} and define
\begin{equation}\label{price}
 g_q(i)=\max_{z\in K_{\kappa q},\,z\ge0}\ \min_{F\in\F_{qk}}
                  \sum_{c\in J_q(i)\setminus F}|v_{ic}|z_c .
\end{equation}
The maximum is taken before the deletion. This order of the operations lets us use
one vector against a set of coordinates determined later by a change of observation.

\begin{lem}[Simultaneous positive scores]\label{acq}
For the above data,
\begin{equation}\label{pay}
 \sum_{q\in\Q}\E_\rho g_q(I)\le C(C_2)(1+k)2^{k/2} M .
\end{equation}
There is no independence or disjointness assumption on the sets $J_q(i)$.
\end{lem}

The rest of the section proves Lemma~\ref{acq}.
For fixed $k$ we separate the orders into classes whose number
depends only on $k$ and $C_2$. Within each class we retain a decreasing
sequence of sets of magnitudes along each row. A successful step imposes a
lower bound on a score using only new coordinates. We show that failures
are rare and then sum all successful bounds at a single point of the last
retained set.

\subsection{Records and spacing of orders}
We prove Lemma~\ref{acq} for any finite initial segment of the dyadic orders, with
bounds uniform in its length. Fix $k$ throughout. Write $r=2^{-k/2}q$.
The case $r<2$ needs no records, including the range $r<1$ where
$\F_{qk}=\{\varnothing\}$. By \eqref{small} with its explicit constants,
\[
 0\le g_q(i)\le A_{\kappa q}(v_i)\le2576q M,\qquad
 \sum_{q:r<2}g_q(i)\le 4\cdot2576\,2^{k/2} M .
\]
Indeed the dyadic orders below $2\cdot 2^{k/2}$ have sum less than $4\cdot 2^{k/2}$.

\lead{The record at one order.}
Divide the exponents $\log_2 q$ with $r\ge2$ into residue classes modulo $n_k$,
chosen below. Process each class separately in increasing order. For row $i$ put
\[
 P_i=\bigcup_{p<q}J_p(i),\quad N_i=J_q(i)\setminus P_i,\quad
 a_i=\|(v_i)_{N_i}\|_1 ,
\]
where $p$ runs just over earlier orders in the same class. The sets $N_i$ thus
formed are disjoint along the row within this class. A history is the sequence of records at these
earlier orders. The next record contains exactly three items.

\begin{enumerate}
\item The set $J_q(i)$. Together with the history this gives $N_i$ in increasing order.
There are at most $\exp(C_2 2^k q)$ choices by \eqref{Jcount}.
\item The coefficient code of Section~\ref{codepage} at $p=q$ for $(|v_i|)_{N_i}$.
Denote by $w_i$ the resulting nonnegative rounded vector, extended by zero.
There are at most $e^{6q}$ such codes. For $C_3=6000$ we have
\[
 0\le w_i\le (|v_i|)_{N_i},\qquad
 A_{\kappa q}((|v_i|)_{N_i}-w_i)\le C_3(a_i+M/q^2).
\]
\item The nonnegative number
\[
 d_i=\frac M{q^2}\left\lfloor
       \frac{q^2}{M}\big(g_q(i)-C_3(a_i+M/q^2)\big)_+
                       \right\rfloor .
\]
There are at most $1+2576q^3$ possibilities, with logarithm at most $11q$.
\end{enumerate}
In particular
\begin{equation}\label{round}
 0\le d_i\le g_q(i)\le d_i+6001(a_i+M/q^2).
\end{equation}
We record $d_i$ directly. The history does not have to determine
$g_q(i)$, a maximizing vector, or the unrounded coefficients of the row.

\lead{Spacing of the orders.}
Given the past, there are at most $\exp(C_4 2^k q)$ possible new records for $C_4=C_2+20$.
Fix
\[
 n_k=\left\lceil\log_2(1+C_4 2^{3k/2})\right\rceil,\qquad R=2^{n_k}.
\]
We have $R\ge10$, $C_4 2^k/(R-1)\le 2^{-k/2}$ and
$n_k\le 1+\log_2(1+C_4)+3k/2$. Before the step at $q$, earlier orders in its
class belong to $\{q/R,q/R^2,\ldots\}$. Hence
\begin{align*}
 \log\#\{\text{histories before }q\}
    &\le C_4 2^k\sum_{p<q}p\le \frac{C_4 2^k q}{R-1}\le r,\\
 |P_i|&\le\sum_{p<q}p\le\frac q{R-1}\le r.
\end{align*}
Here $|J_p(i)|\le p$ follows from the head restriction. Only the past enters
these estimates. The current record can have many more than $e^r$ possible values.

\subsection{A common observation for successive orders}
Start with the set $G_0=\{y:\max_i\ip{|v_i|}y\le2M\}$ of $\nu$-mass at least $1/2$.
At the start of the step each history carries a measurable subset $G\subset G_0$ with
$\nu(G)\ge e^{-r}$. On an outgoing record let
\[
 H_i=\{y:\ip{w_i}y\ge \alpha d_i/4\},
 \qquad \alpha=2^{-k/2}/(2\kappa+4).
\]
Call the record successful if $\nu(G\cap H_i)\ge e^{-8r}$. Keep $G\cap H_i$
for the new history on success, and keep $G$ otherwise. Both choices preserve the
mass requirement at the next order since the next $r$ is at least $10r$.
For the initial step the mass bound holds since $r\ge2$.
Given the past, the new record determines $H_i$ since it gives $w_i$ and $d_i$,
and $\alpha$ depends only on $k$. By induction the previous records determine $G$, so all rows with the
same extended history have the same success decision and the same new set. This
proves that the history count above remains valid. All tests use the original probability $\nu(G\cap H_i)$,
even after several successful steps.

\lead{Claim.} The total $\rho$-mass of failures at this step is at most $2e^{-2r}$.

The histories of mass less than $e^{-3r}$ together have mass at most $e^{-2r}$.
Fix any other history. Suppose that its failing labels have conditional mass at least
$e^{-2r}$. Write $A$ for those labels and $\xi=\rho(\cdot\mid A)$, so
$\rho(A)\ge e^{-5r}$. For every $i\in A$ choose a maximizer $z_i$ of \eqref{price} supported on $J_q(i)$,
which is possible by contraction. These vectors are used only to prove the claim.
They need not be common to the labels with the same record.
Consider the two sets
\begin{align*}
 B_1&=\{x:\xi\{i:x\ge\alpha z_i\}\ge e^{-2r}\},\\
 B_2&=\{y\in G:\xi\{i:y\in H_i\}<e^{-3r}\}.
\end{align*}
Indeed \eqref{orth} and $|J_q(i)|\le q$ imply
\[
 e^{-r}\le\sum_{i\in A}\xi_i\nu\{x:x\ge\alpha z_i\}
 \le\nu(B_1)+e^{-2r}.
\]
Moreover $e^{-3r}\nu(G\setminus B_2)\le\sum_{i\in A}\xi_i\nu(G\cap H_i)<e^{-8r}$
by failure. Hence
\[
 \nu(B_1)\ge e^{-r}-e^{-2r}\ge e^{-2r},\qquad
 \nu(B_2)\ge e^{-r}-e^{-5r}\ge e^{-2r}.
\]
Choose $x\in B_1,y\in B_2$ using \eqref{sep}. With $P$ the common old set, put
\[
 F_0=P\cup\{c:y_c<x_c/4\}.
\]
It has size at most $r+9(4r+1)\le 200r$.

\lead{A common exceptional set.}
The set $F_0$ is now fixed for the whole subfamily $A$. Its choice may depend on
$A$, the points $x,y$ and the collection of witnesses. It is the same set when the
index $i$ ranges over $A$. For any $F\subseteq F_0$ outside $\F_{qk}$, its size is
admissible, so the probability of containment in a head must be less than
$e^{-1000r}$. Consequently
\begin{align}
 \xi\{i:F_0\cap S_q(i)\notin\F_{qk}\}
 &\le\frac{1}{\rho(A)}
   \sum_{\substack{F\subseteq F_0\\F\notin\F_{qk}}}
             \rho\{i:F\subseteq S_q(i)\} \notag\\
 &\le 2^{200r}e^{-1000r+5r}<e^{-4r}.\label{rare}
\end{align}
This is a deterministic count under the original prior. No independence of
$F_0$ from the witnesses or extra union over all possible $F_0$ is used.

For every remaining label with $x\ge\alpha z_i$, the definition of $g_q(i)$ gives
\[
 \ip{w_i}y
 \ge \frac{\alpha}{4}\sum_{c\in J_q(i)\setminus F_0} w_{ic}z_{ic}
 \ge \frac{\alpha}{4}\big(g_q(i)-C_3(a_i+M/q^2)\big).
\]
Indeed on $J_q(i)\setminus F_0$ we have $y_c\ge x_c/4\ge\alpha z_{ic}/4$.
Use $F=F_0\cap S_q(i)$ in the minimum in \eqref{price}. Since
$J_q(i)\subseteq S_q(i)$ the remaining set is exactly $J_q(i)\setminus F_0$,
which lies in $N_i$ because $P\subseteq F_0$. The error in replacing $|v_i|$ by
$w_i$ on that set is tested at the very same $z_i\in K_{\kappa q}$. Nonnegativity also gives the threshold when $d_i=0$.
This makes $\xi\{i:y\in H_i\}\ge e^{-2r}-e^{-4r}>e^{-3r}$, a contradiction.
Thus the conditional failure mass of each history of mass at least $e^{-3r}$
is less than $e^{-2r}$. Average with the original history probabilities and add
the $e^{-2r}$ total mass allowed for the smaller histories. This proves the claim.

\subsection{Summing the scores}\label{hend}
For each row $i$ in the finite construction choose any $y$ in the final
retained set of its history. That set has positive mass. Every successful inequality
on the path holds there. Since the new supports are disjoint,
\[
 \frac{\alpha}{4}\sum_{q\ {\rm successful}}d_i(q)
 \le \sum_q\ip{w_i(q)}y\le\ip{|v_i|}y\le 2M .
\]
This is the only use of the bound defining $G_0$. A single $y$ works along a
given row in a given residue class, and it may differ between rows or classes.
There is no loss proportional to the number of successful orders.

For each row the rounding contributions in \eqref{round} sum to at most
$6001(1+4/3)M$, using $\sum_q a_i(q)\le M$ within the class.
For failures use $d_i(q)\le2576 qM$ and the claim. Even summed over all
orders with $r\ge2$ their expected contribution is bounded by
\[
 5152M\sum_{q:r\ge2}q e^{-2r}
 =5152M\,2^{k/2}\sum_{q:r\ge2}r e^{-2r}\le5152M\,2^{k/2}.
\]
The intervals $[r/2,r]$ have disjoint interiors on this grid, and
$r e^{-2r}\le2\int_{r/2}^r e^{-2x}\dd x$. The success cost per class is at most
$8M/\alpha=8(2\kappa+4)2^{k/2}M$. Adding the small orders, then using the bound
for $n_k$, yields for example
\[
 \sum_q\E_\rho g_q(I)\le
 40000(1+n_k)2^{k/2}M\le C(C_2)(1+k)2^{k/2}M .
\]
All summands are nonnegative and the bounds are uniform over the finite initial
segments. This proves Lemma~\ref{acq}. \hfill$\square$

\section{Comparison of the two radii}\label{join}
We finish Proposition~\ref{positive}. The upper radius uses an actual set of coordinates
at order $q$. The lower one permits fractional losses on the overlap with a competitor.
To pass from one to the other we compare $U_q$ with $L_{\kappa q}$, where both radii
use the same body $K_{\kappa q}$. The following argument explains the choice of the
different frequencies in \eqref{freq}.

\begin{lem}\label{comparison}
For every $q\in\Q$ one can choose sets $J_{qk}(i)\subseteq S_q(i)$
satisfying \eqref{Jcount} at every $k\ge0$, with a common constant
$C_2=C_2(C_1)$, such that
\begin{equation}\label{bridge}
 U_q(i)\le L_{\kappa q}(i)+2\sum_{k\ge0}2^{-k}g_{qk}(i).
\end{equation}
Here $g_{qk}(i)$ is given by \eqref{price} with $J_q=J_{qk}$.
\end{lem}
\begin{proof}
For each row take a minimizing mixture $\lambda$ in \eqref{game} for $L_{\kappa q}(i)$.
On the smaller head $S_q(i)$ put
\[
 d_c=
 \begin{cases}
 1,&c\in R_{\kappa q}(i),\\
 \min(1,2\lambda_c),&c\notin R_{\kappa q}(i).
 \end{cases}
\]
Because $S_q(i)\subseteq S_{\kappa q}(i)$, contraction gives
\begin{equation}\label{keep}
 A_{\kappa q}\big((|v_i|)_{S_q(i)}\odot(1-d)\big)\le L_{\kappa q}(i).
\end{equation}
Set $d_c=0$ outside the smaller head and define its dyadic level sets
\[
 J_{qk}(i)=\{c\in S_q(i):2^{-k-1}<d_c\le2^{-k}\},\qquad k\ge0.
\]
\lead{Counting the possible levels.}
For each $k$ the sets $J_{qk}(i)$ obey \eqref{Jcount}. Indeed the cumulative $R_{\kappa q}$
has at most $\exp(100000 \kappa q)$ possible values, by the bound on $\U_p$ in
Section~\ref{frequent} and $\sum_{p\le \kappa q}p<2\kappa q$. For $k=0$ its contribution to
$J_{qk}(i)$ can be recorded as one of at most $2^{\kappa q}$ subsets. For $k>0$ the
intersection is empty. Outside $R_{\kappa q}(i)$ every position in $J_{qk}(i)$ has
$\lambda_c>2^{-k-2}$. The \emph{same} $\lambda$ works for all those positions,
so
\[
 J_{qk}(i)\setminus R_{\kappa q}(i)\in[\G_{\kappa q}]_{2^{-k-2}} .
\]
Since $\log|\G_{\kappa q}|\le (b+\log2)\kappa q$, Lemma~\ref{count} gives
\[
 \log|\{J_{qk}(i):1\le i\le m\}|
 \le (100000+\log2)\kappa q+12\cdot2^{k+2}(1+b+\log2)\kappa q
 \le C_2\,2^k q
\]
with $C_2=\kappa(100001+48(b+2))$. The downward closure of the fractional cover
family allows any subset of the covered coordinates. This is why the smaller
head itself never has to be recorded.

\lead{Returning to actual sets.}
For the sets just constructed, use \eqref{game} with
$\gamma=1$ to choose a mixture $\eta$ of the indicators of $\F_{qk}$ with
\[
 A_{\kappa q}\big((|v_i|)_{J_{qk}(i)}\odot(1-\eta)\big)=g_{qk}(i).
\]
The actual set $E^k=\{c\in J_{qk}(i):\eta_c\ge1/2\}$ belongs to $[\F_{qk}]_{1/2}$.
For $c\in J_{qk}(i)\setminus E^k$ we have $1\le 2(1-\eta_c)$.
Coordinate contraction on that level alone gives
\begin{equation}\label{subpiece}
 A_{\kappa q}\big((|v_i|)_{J_{qk}(i)\setminus E^k}\big)\le 2g_{qk}(i).
\end{equation}
The union $E=\bigcup_k E^k$ is allowed in the definition of $U_q$. This is a
trial set. The earlier minimizing set $E_q(i)$ stays fixed, so the lower radius and
its optimizing mixture do not have to be recomputed. Coordinate by coordinate,
\[
 (|v_i|)_{S_q(i)\setminus E}
 \le (|v_i|)_{S_q(i)}\odot(1-d)
       +\sum_{k\ge0}2^{-k}(|v_i|)_{J_{qk}(i)\setminus E^k}.
\]
If $d_c=0$ the first term suffices. For $c$ remaining in a positive level the
second term adds at least $d_c|v_{ic}|$. By monotonicity of $A_{\kappa q}$, its triangle
inequality, \eqref{keep} and \eqref{subpiece}, we obtain \eqref{bridge}.
\end{proof}

\begin{proof}[Proof of Proposition~\ref{positive}]
In \eqref{bridge} the coefficient of $L_{\kappa q}(i)$ is exactly one.
Every $L_q(i)$ vanishes for sufficiently large $q$. As $\kappa=2^8$, shifting the
dyadic index gives the exact identity
\[
 \sum_{q\in\Q}\big(L_{\kappa q}(i)-L_q(i)\big)
 =-\sum_{j=0}^7 L_{2^j}(i)\le0 .
\]
Subtract $L_q(i)$ in \eqref{bridge} and sum first over orders. In the nonnegative
remainder interchange the sums and apply Lemma~\ref{acq} for each $k$.
\begin{equation}\label{sumend}
 \sum_{q\in\Q}\E_\rho[U_q(I)-L_q(I)]
 \le CM \sum_{k\ge0}(1+k)2^{-k/2}\le C'M.
\end{equation}
This proves \eqref{positiveineq} by \eqref{red} and Lemma~\ref{pairlemma}.
\end{proof}

\subsection{Order of the constants}\label{order8}
The following choices make the dependence of the constants explicit.
\begin{center}\small
\begin{tabular}{@{}ll@{}}
\toprule
Parameter & Choice and purpose\\
\midrule
$\kappa$ & $256$ for the two radii $256q$ and $128q$\\
$C_1$ & $4$ after including the regular approximants\\
$a$ & $C_1+101000$ in the preliminary partition bound\\
$b$ & $a+100$ for the rare overlap in Lemma~\ref{pairlemma}\\
$C_2$ & $\kappa(100001+48(b+2))$ for the number of level sets\\
$C_3,\ C_4$ & $6000,\ C_2+20$ for the error and the new record\\
$n_k$ & $\lceil\log_2(1+C_4 2^{3k/2})\rceil$ for history spacing\\
\bottomrule
\end{tabular}
\end{center}
For Proposition~\ref{positive} with arbitrary $C_1\ge0$ use that value in place
of four. The size of $\U_q$ was bounded before $a,b$ were fixed. In particular it
does not involve $C_2$ or $n_k$. The numerical bound $C_0$ for Lemma~\ref{test}
can now be fixed using \eqref{red}, \eqref{sumend} and the decomposition.
Its final threshold $\tau$ determines the partitions to which we apply the result.
Their allowed number of cells $q+1\le e^{3q}$ is independent of $\tau$.

\section{Transfer to the prescribed law}\label{prior}
\begin{proof}[Proof of the upper bound in Theorem~\ref{main}]
By Proposition~\ref{widthbound}, $\cost(S,\pi)\le C W_X(S)$ on every
sublist for every prior on it. We transfer this bound to $B_X(T,\rho)$,
since $W_X(T)$ may greatly exceed the prescribed gain.
Put $B=B_X(T,\rho)$ and choose offsets $b_i$ with
\[
 \E\max_i(\ip{t_i}X-b_i)=0,\qquad \sum_i\rho_i b_i=B .
\]
Indeed minimize $\sum_i\rho_i b_i+\E\max_i(\ip{t_i}X-b_i)$ modulo common shifts.
On $\min b_i=0$ the second term is nonnegative, giving coercivity.
Let $J(x)$ be the set of maximizing labels at the minimizer and
$\mathcal L$ the set of distributions of randomized selections from $J(X)$.
It is the compact convex sum of the simplices on nonempty tie sets $A$,
weighted by $\Prob\{J(X)=A\}$. In direction $v$ the right derivative is
\[
 \ip\rho v-\E\min_{i\in J(X)}v_i
 =\ip\rho v-\min_{\lambda\in\mathcal L}\ip\lambda v .
\]
The maximum has directional quotients bounded by
$\|v\|_\infty$, so dominated convergence applies. Nonnegativity in all directions implies $\rho\in\mathcal L$ by
separation. A maximizing selection of this law attains the dual bound. Shift the
offsets so that the expected maximum is zero. Now $b_i\ge0$ by centering. If $B=0$, all offsets vanish and the maximum has mean zero. Its
difference from each score is nonnegative with mean zero, so every pair
of scores agrees almost surely. Then $\cost(T,\rho)=0$.
Otherwise take $*$ minimizing $b_i$.

Set $H_j=4\cdot2^j B$, $n_j=j+1$, $S_0=\{i:b_i\le H_0\}$ and
$S_j=\{i:H_{j-1}<b_i\le H_j\}$ for $j\ge1$. With $w_j=\rho(S_j)$ we have
$w_0\ge3/4$ by Markov's inequality and
$\sum_j w_jH_j\le4B+2\sum_i\rho_i b_i=6B$. On each nonempty stratum
the maximum of the original scores is bounded by the maximum of the
shifted scores plus $H_j$, so $W_X(S_j)\le H_j$.
For $i\in S_j$, using rows $i,*$ in the maximum gives
$\E(\ip{t_i-t_*}X-(b_i-b_*))_+\le b_*\le B$. Symmetry yields
$\Prob(|\ip{t_i-t_*}X|>2H_j)\le 2B/H_j=2^{-n_j}$.
By log-concavity of the absolute survival the bound at $2uH_j$, $u\ge1$, is
$2^{-un_j}$. Thus for $s_j=16H_j/n_j$ and $G_s(v)=s\Lambda(v/s)$,
\[
 G_{s_j}(t_i-t_*)\le C H_j.
\]
Indeed for $Z=\ip{t_i-t_*}X$ the moment of $|Z|/s_j$ satisfies
\[
 \E e^{|Z|/s_j}
 \le e^{n_j/8}+\frac{n_j}{8}\int_1^\infty
      \exp[-u n_j(\log2-1/8)]\dd u
 \le e^{n_j/8}+1 .
\]
This gives the bound on taking logarithms and multiplying by $s_j$.

\lead{Combining the couplings.}
Since $\cost(T,\rho)=2\int_0^\infty R(2s)\dd s$, we bound $R(2s)$.
Keep each nonempty stratum with $s<s_j$ separate, using its optimal
coupling at $2s$ for the conditional prior $\rho(\cdot\mid S_j)$. Merge all remaining strata and use an independent pair
in the merged group. Choose each group with its original probability. Thus both
label marginals remain $\rho$. If $A$ is the common group label, the information
identity $I(I;J)=H(A)+I(I;J\mid A)$ follows because both endpoints determine $A$.
The contribution from the separate groups, including the factor two,
is bounded by $\sum_{j:w_j>0}w_j\cost(S_j,\rho(\cdot\mid S_j))\le C\sum_j w_jH_j$.
For the merged atom of mass $w$, use $-w\log w\le1-w=\sum_{j:s<s_j}w_j$.
Consequently the group entropy contributes at most
\[
 2\sum_{j:w_j>0}s_jw_j\log(e/w_j)
 \le 2\sum_j s_j\big((1+2n_j)w_j+e^{-2n_j}\big)\le CB .
\]
Indeed $x\log(1/x)\le 2n_jx+e^{-2n_j}$ by maximizing the difference.
For the last inequality use $s_jn_j=16H_j$ and $2e^{-2}<1$.

When present, the merged group contains $S_0$ since $s_j\ge s_0$.
Thus the unconditional probability of any pair $(i,l)$ in that
group is $\rho_i\rho_l/w\le4\rho_i\rho_l/3$. For $i\in S_j,l\in S_k$ and
$r=\max(s_j,s_k)$,
\[
 \int_r^\infty D((t_i-t_l)/(2s))\dd s
 =G_r((t_i-t_l)/2)
 \le \tfrac12[G_{s_j}(t_i-t_*)+G_{s_k}(t_l-t_*)].
\]
This follows by convexity, evenness and monotonicity of $G_s$ in $s$.
Summing against the product masses and including the temperature factor
two bounds the merged contribution by $C\sum_j w_jH_j\le CB$.
This proves the upper bound in \eqref{mainbound}.
\end{proof}

\section{One measure for all scales and consequences}\label{one}
\begin{proof}[Proof of Corollary~\ref{onecor}]
Use the full list, including any labels of zero $\rho$-mass.
At fixed $s$ the weighted sum of row integrands is the minimum over all channels
$P_{J\mid I}$, $I\sim\rho$, of
\[
 I(I;J)+\KL(\mathcal L(J)\Vert\pi)+\E D((t_I-t_J)/s).
\]
This follows from the Gibbs variational formula separately in each row, then the
entropy chain rule. If no column of positive $\pi$-mass has finite
cost in a row of positive $\rho$-mass, both sides are infinite.
Taking $\pi=\rho$ and a matched coupling proves
$\sum_i\rho_i F_\rho(i)\le\cost(T,\rho)$.
Conversely, Proposition~\ref{interpolate} bounds the objective for every
channel from below by $I(9s/4)/3$. Integrating and applying
Proposition~\ref{gain} proves the leftmost inequality in \eqref{oneprior}.
Theorem~\ref{main} gives the upper bound for unconditional $X$.

For \eqref{onewidth} we use the minimax identity
\begin{equation}\label{minid}
 \min_\pi\max_i F_\pi(i)
  =\sup_\rho\inf_\pi\sum_i\rho_i F_\pi(i).
\end{equation}
First restrict $\pi$ to the relative interior of the simplex. There
$F_\pi(i)$ is finite, convex and continuous in $\pi$. Indeed on a bounded
interval of scales its integrand is at most $-\log\pi_i$, while at infinity
it is bounded by the maximum of the finitely many distortions, which is
$O(s^{-2})$ for fixed $X,T$. Sion's theorem~\cite{Sion} applies with the
compact simplex of $\rho$ and the convex set of strictly positive $\pi$.
It yields \eqref{minid} with both optimizations over $\pi$ interpreted
as infima over that set.

For either objective as a function of $\pi$, mixing any finite-valued
competitor with a proportion $\delta$ of the uniform law increases the
value by at most $\delta\max_i F_{\rm unif}(i)$ by convexity. Hence we can
take both infima over the closed simplex. Fatou's lemma gives lower
semicontinuity, so the infimum on the left is attained. Now apply
\eqref{oneprior} and $\max_\rho B_X(T,\rho)=W_X(T)$.
\end{proof}

\begin{rem}[A formula without derivatives]\label{nodiff}
The cost $C_X(h)=\Lambda(2h)-2\Lambda(h)$, infinite if the double tilt diverges,
satisfies $D(h)\le C_X(h)\le D(2h)$ by the two tangent inequalities on the ray.
Replacing $D$ by $C_X$ in any of the integrated formulas changes the respective
quantity by a factor between one and two, by the change of scale $s\mapsto s/2$.
In particular, for $Z_{ij}=\ip{t_i-t_j}X$ the kernel in \eqref{defF}
can be replaced by
\[
 e^{-C_X((t_i-t_j)/s)}
 =\frac{(\E e^{Z_{ij}/s})^2}{\E e^{2Z_{ij}/s}},
\]
with value zero whenever the denominator is infinite.
\end{rem}

\begin{cor}[The positive process with prescribed masses]
Let $X$ be unconditional and log-concave, $Y=|X|$ and $\nu=\mathcal L(Y)$.
For nonnegative rows $a_i$, let
\[
 B_Y^+(A,\rho)=\sup_{I\sim\rho,\,Y\sim\nu}\E\ip{a_I}Y,
 \qquad
 K_s(a,b)=2^{-d}\sum_{\sigma\in\{-1,1\}^d}
 e^{-D((a-\sigma\odot b)/s)}.
\]
The cost is determined by the joint source through
$\Lambda(h)=\log\E\prod_c\cosh(h_cY_c)$. Then
\begin{align*}
 B_Y^+(A,\rho)&\asymp
 \sum_i\rho_i\int_0^\infty-\log\sum_j\rho_j K_s(a_i,a_j)\dd s,\\
 \E\max_i\ip{a_i}Y&\asymp
 \min_{\pi}\max_i\int_0^\infty-\log\sum_j\pi_j K_s(a_i,a_j)\dd s.
\end{align*}
\end{cor}
\begin{proof}
Consider the enlarged list $(\sigma\odot a_i)_{i,\sigma}$ with prior
$\rho$ times the uniform sign law. Its gain is exactly $B_Y^+(A,\rho)$.
Indeed $\ip{\sigma\odot a_i}X\le\ip{a_i}{|X|}$ pointwise. For the reverse
inequality, couple $I$ to $Y$ and draw fresh
independent signs $\ve$. Take $X=\ve\odot Y$ and the label $(I,\ve)$.
By unconditionality $D$ is invariant under any common sign change, so the row sum
for this prior at $(i,\sigma)$ is $\sum_j\rho_j K_s(a_i,a_j)$. Apply \eqref{oneprior}. For the width formula
apply \eqref{onewidth} to the enlarged list and average an optimal measure over
the common sign action. This preserves optimality by invariance and convexity
and gives a measure of the form $\pi$ times uniform signs.
\end{proof}

\begin{rem}[Ordered convex hulls]
Let $X$ be as in the upper bound of Theorem~\ref{main}.
Suppose $T-z\subset\operatorname{absconv}\{a_1,\ldots,a_N\}$ for some $z$ and
$\|\ip{a_j}X\|_{\log(e+j)}\le M_0$. Then for \emph{every} prior on the rows,
\[
 \cost(T,\rho)\le C M_0 .
\]
Indeed Markov at $eM_0$ and log-concavity of each absolute survival give
$\Prob(|\ip{a_j}X|>ueM_0)\le(e+j)^{-u}$ for $u\ge1$ when $M_0>0$.
Summing and integrating for $u\ge2$ gives $W_X(T)\le\E\max_j|\ip{a_j}X|\le CM_0$.
Apply the upper comparison. This consequence allows an arbitrary number of
summands in each convex combination. The vector of generator scores need not be unconditional.
\end{rem}

\begin{rem}[Infinite index sets]
For an infinite index set with a countable dense subfamily the width assertion
passes to the supremum over finite sublists by anchoring at a fixed row and using
monotone convergence. No optimizer on an infinite alphabet is needed.
\end{rem}

\clearpage
\section*{Acknowledgements}
The author gratefully acknowledges substantial assistance from Claude
(Anthropic) and ChatGPT (OpenAI) in exploring approaches, developing and
checking arguments, and preparing the manuscript. The author takes
responsibility for the content of this paper.

\end{document}